\documentclass[11pt]{article}

\usepackage[T1]{fontenc}
\usepackage{lmodern}
\usepackage{amsmath,amssymb,amsthm,mathtools}
\usepackage{enumitem}
\usepackage{geometry}
\usepackage{microtype}
\usepackage[hidelinks]{hyperref}
\usepackage{indentfirst}
\usepackage{amsmath,amsthm,tikz,float,amssymb}

\hypersetup{
	colorlinks,
	linkcolor={red!90!black},
	citecolor={green!60!black},
	urlcolor={blue!60!black}
}

\allowdisplaybreaks

\usepackage{authblk}

\newtheorem{theorem}{Theorem}[section]
\newtheorem{lemma}[theorem]{Lemma}

\newtheorem{conjecture}[theorem]{Conjecture}
\newtheorem{question}[theorem]{Question}
\newtheorem*{remark}{Remark}
\newtheorem{claim}{Claim}

\newtheorem{corollary}[theorem]{Corollary}

\newenvironment{MainThmproof}
{\begin{proof}[{Proof of Theorem \ref{ThmLowBound}}]}
{\end{proof}}

\newenvironment{MainThmproofSec}
{\begin{proof}[{Proof of Theorem \ref{ThmUpBound}}]}
{\end{proof}}

\title{On the density of connected sets of graphs}
\author[1]{Huiting Cai}
\author[1]{Hangdi Chen\thanks{Corresponding author.  Email: hangdichen@ptu.edu.cn}}
\author[2]{Yaojun Chen}
\affil[1]{ Fujian Key Laboratory of Financial Information Processing, Putian University,

Putian 351100, P.R. China}
\affil[2]{School of Mathematics, Nanjing University, Nanjing 210093, P.R. China}

\date{}

\begin{document}

\maketitle

\begin{abstract}
For a connected graph $G$ of order $n$, let $D(G)$ be the average size of a nonempty connected vertex set divided by $n$. Jamison (JCT-B, 1983) proved that $D(G)>\frac{1}{3}$ for trees, and Haslegrave (DM, 2022) and Vince (JCT-B, 2022) independently extended this bound to all connected graphs. For connected graphs of minimum degree at least three,  Vince  conjectured that $D(G)> \frac{1}{2}$ (JGT, 2020) and asked for the best upper bound on $D(G)$ (JCT-B, 2022). Chen and Ma (arXiv, 2026) proved the conjectured lower bound. We give a short double-counting proof of their result and prove that $D(G)\le\frac{5}{6}-\frac{6}{5n}$, with equality if and only if $G\cong K_4$. Since the densities of Vince's cubic necklace graphs tend to $\frac{5}{6}$, this answers the open question of Vince (JCT-B, 2022) and both questions of Haslegrave (JGT, 2022) on the asymptotic maximum density. 


\end{abstract}

\section{Introduction}

All graphs considered here are finite, simple and undirected. For a graph $G$, let $V(G)$ and  $E(G)$ denote its \emph{vertex set} and \emph{edge set}, respectively. The \emph{order} of $G$ is $|V(G)|$.  For $v\in V(G)$, let $N_G(v)$ be the set of vertices adjacent to $v$.  The \emph{degree} of a vertex $v$ in a graph $G$ is $d_G(v)=|N_G(v)|$. The \emph{minimum degree} of $G$ is $\delta (G)=\min\{d_G(v): v\in V(G)\}$. For $U\subseteq V(G)$, write $G[U]$ for the subgraph induced by $U$ and $G-U$ for $G[V(G)\setminus U]$. We abbreviate $G-\{v\}$ to $G-v$.

A \emph{component} of $G$ is a maximal connected subgraph. A vertex is a \emph{cut vertex} if its deletion increases the number of components. Let $CV(G)$ denote the set of cut vertices of $G$. A connected graph of order at least three is $2$-\emph{connected} if it has no cut vertex.

A \emph{connected set} of $G$ is a nonempty vertex set that induces a connected subgraph. Write \[\mathcal{C}(G)=\{U\subseteq V(G):U\ne\emptyset~\textup{and}~G[U]~\textup{is}~\textup{connected}\},\]
and define \[N(G)=|\mathcal{C}(G)|\quad\textup{and}\quad S(G)=\sum_{U\in\mathcal{C}(G)}|U|.\]
The average size of a connected set and the \emph{density} of connected sets are, respectively, 
\[A(G)=\frac{S(G)}{N(G)}\quad\textup{and}\quad D(G)=\frac{A(G)}{|V(G)|}.\]

Jamison \cite{Jamison1983JCTB} initiated the study of these parameters for trees in 1983. He proved that among trees of order $n$, the path $P_n$ uniquely minimizes $A(G)$, with $A(P_n)=(n+2)/3$. Subsequent work treated both trees and other graph classes \cite{Hasle2014JCTB, Jamison1984JCTB, Kroeker2018JCMol, Meir1983Moon, Mol2019Oellermann, Stephens2018Oellermann, Vince2010JCTBWang, Vince2021DM, Wagner2016JGTWang, Yan2006Yeh}. Kroeker, Mol, and Oellermann \cite{Kroeker2018JCMol} conjectured that the path also minimizes $A(G)$ over all connected graphs of the same order. Haslegrave  \cite{Hasle2022DM} and Vince \cite{Vince2022JCTB} independently proved this conjecture.

\begin{theorem}
\textup{(Haslegrave \cite{Hasle2022DM}, Vince \cite{Vince2022JCTB})}.  If $G$ is a connected graph of order $n$, then \[A(G)\ge \frac{n+2}{3},\]
with equality if and only if $G$ is a path. In particular, $D(G)>1/3$.
\end{theorem}

Although $D(G)> \frac{1}{3}$ for all connected graphs $G$, it was shown that $D(G)\ge \frac{1}{2}$ for a large subclass of connected graphs \cite{Vince2010JCTBWang, Vince2020JGT}. Motivated by these results, Vince  \cite{Vince2020JGT} proposed the following conjecture.

\begin{conjecture}\label{Conj2022Vince}
\textup{(Vince \cite{Vince2020JGT})}.  For any connected graph $G$, all of whose vertices have degree at least $3$, then $D(G)>\frac{1}{2}$. 
\end{conjecture}
It is also natural to ask how large $D(G)$ can be under the same minimum-degree condition. Haslegrave  \cite{Hasle2022JGT} showed that every nontrivial connected graph with no vertex of degree two has density less than $0.95831$. He also asked for the asymptotic maximum density of connected cubic graphs and whether this value changes when the class is extended to all connected graphs of minimum degree three. Vince posed the following related question. 

\begin{question}\label{Ques2022Vince}
\textup{(Vince \cite{Vince2022JCTB})}. What is the upper bound on the density of connected graphs all of whose vertices have degree at least $3$?
\end{question}

Since $D(G)>\frac{1}{2}$ is equivalent to $2S(G)-nN(G)>0$, a lower bound on this difference suffices to settle Conjecture \ref{Conj2022Vince}. Chen and Ma \cite{Chen2026Ma} proved the following stronger inequality. We give a short double-counting proof in Section \ref{DGLowBound}.

\begin{theorem}\label{ThmLowBound}
\textup{(Chen and Ma \cite{Chen2026Ma})} Let $G$ be a connected graph of order $n$ with $\delta(G)\ge 3$. Then \[2S(G)-nN(G)\ge n.\] 
Equality holds for $G\cong K_n$. 
\end{theorem}
\begin{remark}
Chen and Ma \cite{Chen2026Ma} also proved the same inequality for every $2$-connected graph. We give the corresponding argument at the end of Section \ref{DGLowBound}.
\end{remark}
Combining Theorem \ref{ThmLowBound} with the elementary bound $N(G)\le 2^n-1$ gives the sharp lower bound on the density.
\begin{corollary}\label{CorMain}
\textup{(Chen and Ma \cite{Chen2026Ma})} If $G$ is a connected graph of order $n$ with $\delta(G)\ge 3$, then \[D(G)\ge \frac{2^{n-1}}{2^n-1},\] 
with equality if and only if $G=K_n$.
\end{corollary}
\begin{proof}
Theorem \ref{ThmLowBound} gives $S(G)\ge \frac{n}{2}(N(G)+1)$. Hence \[D(G)=\frac{S(G)}{nN(G)}\ge\frac{1}{2}+\frac{1}{2N(G)}.\] 
There are at most $2^n-1$ nonempty vertex subsets, so \[D(G)\ge\frac{1}{2}+\frac{1}{2N(G)}\ge\frac{2^{n-1}}{2^n-1}.\]
Equality requires $N(G)=2^n-1$. In particular, every two-element vertex set is connected, so $G=K_n$. Conversely, $K_n$ attains equality in both inequalities. 
\end{proof}

We now turn to Question \ref{Ques2022Vince} of Vince  \cite{Vince2022JCTB} and both questions of Haslegrave \cite{Hasle2022JGT}. Our upper bound depends on the order of the graph and determines the supremum over all orders.
\begin{theorem}\label{ThmUpBound}
If $G$ is a connected graph of order $n$ with $\delta(G)\ge 3$, then \[D(G)\le \frac{5}{6}-\frac{6}{5n}.\] 
Equality holds if and only if $G\cong K_4$.
\end{theorem}
\begin{remark}
Vince's necklace graphs $Q_k$ are $3$-regular and satisfy $D(Q_k)\rightarrow \frac{5}{6}$ as $k\rightarrow \infty$ \cite{Vince2020JGT}. Theorem \ref{ThmUpBound} shows that both the supremum and the asymptotic maximum of $D(G)$ are $\frac{5}{6}$, even for connected cubic graphs. This answers Question \ref{Ques2022Vince} and both questions of Haslegrave \cite{Hasle2022JGT}. Equality at $K_4$ shows that the coefficient $\frac{6}{5}$ is best possible.
\end{remark}

In Section \ref{DGLowBound}, we prove Theorem \ref{ThmLowBound} by comparing the degree sums on the two sides of an auxiliary bipartite graph. In Section \ref{DGUpBound}, we prove Theorem \ref{ThmUpBound} by applying a discharging argument to the expanded block-cut trees of connected induced subgraphs.

\section{Proof of Theorem \ref{ThmLowBound}}\label{DGLowBound}
Let $G$ be a connected graph of order $n$. We first express $2S(G)-nN(G)$ in terms of three families of pairs. Define 
\[X=\{(x,U):U\in \mathcal{C}(G),~x\in V(G)\setminus U,~|N_G(x)\cap U|\ge 1\},\]
\[Y=\{(x,U):U\in \mathcal{C}(G),~x\in V(G)\setminus U,~|N_G(x)\cap U|=0\},\]
\[W=\{(y,Q):Q\in \mathcal{C}(G),~|Q|\ge 2,~\textup{and}~y\in CV(G[Q])\}.\]
Each pair in $X$ extends a connected set by one vertex. Counting these extensions in two ways gives the following identity. 
\begin{lemma}\label{lemMainEqua}
For every connected graph $G$ of order $n$, \[2S(G)-nN(G)=n+|W|-|Y|.\]
\end{lemma}
\begin{proof}

Let $J=\{(y,Q):Q\in \mathcal{C}(G),~|Q|\ge 2,~\textup{and}~y\in Q\setminus CV(G[Q])\}$. Define $f:J\rightarrow X$ by $f(y,Q)=(y,Q\setminus \{y\})$. By the definition of $J$ and $X$, $f$ is a bijection. So $|J|=|X|$.

For every $Q\in \mathcal{C}(G)$ with $|Q|\ge 2$ and every $y\in Q$, we have either $(y,Q)\in W$ or $(y,Q)\in J$. By the definition of $W$ and $J$, we have \[\sum_{\substack{Q\in\mathcal{C}(G),\\|Q|\ge 2}}|Q|=|W|+|J|.\]
Since $f$ is a bijection, 
\begin{equation}\label{equ1}
S(G)=n+\sum_{\substack{Q\in\mathcal{C}(G),\\|Q|\ge 2}}|Q|=n+|W|+|X|.
\end{equation}
Counting a vertex outside a connected set gives 
\begin{equation}\label{equ2}
|X|+|Y|=\sum_{U\in\mathcal{C}(G)}|V(G)\setminus U|=\sum_{U\in\mathcal{C}(G)}(n-|U|)=nN(G)-S(G).
\end{equation}
Equations (\ref{equ1}) and (\ref{equ2}) give $2S(G)-nN(G)=n+|W|-|Y|$.
\end{proof}

By Lemma \ref{lemMainEqua}, it suffices to show that $|W|\ge |Y|$. We compare these families by joining pairs along induced paths. For $(x,U)\in Y$, an \emph{induced $(x,U)$-path} is an induced path $P=xv_1\cdots v_k$, with $k\ge 1$, disjoint from $U$, whose last vertex $y=v_k$ is its only vertex with a neighbor in $U$. Define a bipartite graph $H$ with parts $Y$ and $W$ by joining $(x,U)$ to $(y,Q)$ whenever some induced $(x,U)$-path $P$ ends at $y$ and satisfies $Q=V(P)\cup U$. A shortest path to $U$ supplies at least one such edge. 

\begin{lemma}\label{lemYHDegree}
For any vertex $v=(x,U)\in Y$, $d_{H}(v)\ge 1$.
\end{lemma}
\begin{proof}
Choose any vertex $v=(x,U)\in Y$. Take a shortest path from $x$ to $U$, and write its last edge as $yz$ with $z\in U$. Since $x$ has no neighbor in $U$, $y\ne x$. Deleting $z$ leaves an induced path $P$ from $x$ to $y$. A neighbor in $U$ of any earlier vertex of $P$ would give a shorter path to $U$. Thus $P$ is an induced $(x,U)$-path. Set $Q=V(P)\cup U$. The graph $G[Q]$ is connected, and deleting $y$ separates $U$ from $V(P)\setminus\{y\}$. Hence, $(y,Q)\in W$ is a neighbor of $(x,U)$. 
\end{proof}
On the other side of $H$, deleting the marked cut vertex determines the possible neighbors.
\begin{lemma}\label{lemWHDegree}
For any vertex $v=(y,Q)\in W$, $d_{H}(v)\le 2$.
\end{lemma}
\begin{proof}
Let $v=(y,Q)$ be any vertex of $W$. Suppose that there exists $(x,U)\in Y$ such that $(x,U)(y,Q)\in E(H)$. By the definition of $H$, there exists an induced $(x,U)$-path $P$ that ends at $y$ and satisfies $Q=V(P)\cup U$. Let $B=V(P)\setminus\{y\}$. Note that $B$ and $U$ are the vertex sets of the two connected components of $G[Q\setminus\{y\}]$. 

Let $(z,T)\in Y$ be any vertex such that $(z,T)(y,Q)\in E(H)$. Then $T=U$ or $T=B$. Once $T$ is fixed, the other component of $G[Q\setminus\{y\}]$ is a fixed induced path. Moreover, $z$ is also fixed. Hence, $d_{H}(v)\le 2$.
\end{proof}
To bring the minimum degree on the $Y$ side up to two, we need additional edges that can be distinguished from those defined by induced paths. For a graph $G$ and $y\in V(G)$, call a nonempty set $T\subseteq V(G)\setminus\{y\}$ a \emph{$y$-induced path set} if $G[T\cup\{y\}]$ is an induced path and $y$ is one of its endvertices. Let $R(y)$ be the family of nonempty subsets of $V(G)\setminus\{y\}$ that are not $y$-induced path sets, and put 
 \[\mathcal{E}(G,y)=\{T:T\in R(y)\textup{ and }G[T\cup\{y\}]\textup{ is connected}\}.\]
The next lemma supplies a distinct set in $\mathcal{E}(G,y)$ for each vertex other than $y$.

\begin{lemma}\label{lemGenJec}
Let $G$ be connected, let $y\in V(G)$, and put $C=V(G)\setminus\{y\}$. If $C\neq \emptyset$ and every vertex of $C$ has degree at least three in $G$, then there is an injection $\phi_{G_C}$ from $C$ to $\mathcal{E}(G,y)$.  
\end{lemma}
\begin{proof}
For every $v\in C$, let $I_v$ be the component of $G-v$ containing $y$, and set $T_v=V(I_v)\setminus\{y\}$. We claim that at most one of the sets $T_v$ is empty. Otherwise, suppose to the contrary that $u\ne v$ and $T_u=T_v=\emptyset$. This implies $V(I_u)=V(I_v)=\{y\}$. So $y$ is an isolated vertex in $G-u$ and $G-v$. Since $G$ is connected, we have $N_G(y)=\{u\}$ and $N_G(y)=\{v\}$, a contradiction. 

Now we define a map $\phi_{G_C}$ from $C$ to $\mathcal{E}(G,y)$. If $T_v\neq \emptyset$ for every $v\in C$, then define $\phi_{G_C}(v)=T_v$. Otherwise, let $v'$ be the unique vertex such that $T_{v'}=\emptyset$. Moreover, define $\phi_{G_C}(v')=C$ and $\phi_{G_C}(v)=T_v$ for every $v\ne v'$. Note that $\phi_{G_C}(v)\neq \emptyset$ for every $v\in C$.

We claim that $\phi_{G_C}(v)\in \mathcal{E}(G,y)$ for every $v\in C$. Since $d_G(v)\ge 3$ for every $v\in C$, $C$ is not a $y$-induced path set. By the definition of $\mathcal{E}(G,y)$, we have $C\in \mathcal{E}(G,y)$. Then, we only need to show $T_v\in \mathcal{E}(G,y)$ for every $v$ with $T_v\neq \emptyset$. By the definition of $I_v$ and $T_v$, we have $G[T_v\cup\{y\}]=I_v$, which is connected. If $T_v$ is a $y$-induced path set, then $I_v$ is an induced path and $y$ is one of its endvertices. Moreover, let $w$ be the other endvertex of $I_v$. Then $d_{I_v}(w)=1$, and hence $d_G(w)\le d_{I_v}(w)+1\le 2$, a contradiction. Therefore, $T_v\in \mathcal{E}(G,y)$ for every $v$ with $T_v\neq \emptyset$.

Finally, we show $\phi_{G_C}$ is an injection. Since $v\in C$ and $v\notin T_v$, we have $C\ne T_v$. Suppose that $T_u=T_v$ for distinct $u,v\in C$. Since $u\notin T_u$, equality gives $u\notin T_v$. Moreover, $u\notin V(I_v)$. So every $(y,u)$-path in $G$ contains $v$. By symmetry, every $(y,v)$-path in $G$ contains $u$. This is impossible, a contradiction. Hence, the sets $T_v$ are pairwise distinct.  So $\phi_{G_C}$ is an injection. 
\end{proof}
To decide where to apply the injection, we first identify a separating vertex. Suppose that $u=(x,U)\in Y$ has degree one in $H$, and let $(y,Q_0)$ be its unique neighbor. The path witnessing the edge is $G[Q_0\setminus U]$, oriented from $x$ to $y$. We claim that $y$ separates $x$ from $U$ in $G$. Indeed, if the component of $G-y$ containing $x$ met $U$, it would contain all of $U$ since $G[U]$ is connected. By an argument similar to that in Lemma \ref{lemYHDegree}, a shortest path from $x$ to $U$ in that component would give a second neighbor in $H$ whose first coordinate differs from $y$.

Now assume that $\delta(G)\ge 3$. For every $y\in V(G)$ and each component $B$ of $G-y$, let $G_{y,B}=G[V(B)\cup\{y\}]$. The graph $G_{y,B}$ is connected and every vertex of $B$ retains its degree in $G$. By Lemma \ref{lemGenJec}, we may fix one injection $\phi_{y,B}: V(B)\rightarrow \mathcal{E}(G_{y,B},y)$ for each such pair $(y,B)$. For each $u=(x,U)$ of degree one in $H$ as above, take $B$ to be the component of $G-y$ containing $x$, and put $S=\phi_{y,B}(x)$ and $Q=U\cup S\cup \{y\}$. Add the edge from $u$ to $(y,Q)$, and denote the resulting graph by $F$. We first verify that each such edge gives $u$ a second neighbor in $W$.

\begin{lemma}\label{lemYFdeg}
For any vertex $u=(x,U)\in Y$, $d_{F}(u)\ge 2$.
\end{lemma}
\begin{proof}
It suffices to verify the new edge when $d_H(u)=1$. With the notation above, $y$ has a neighbor in $U$, and $G[S\cup\{y\}]$ is connected. Hence, $G[Q]$ is connected. By the definition of $\mathcal{E}(G_{y,B},y)$, we have $S=\phi_{y,B}(x)\subseteq V(B)$, and so  $U$ and $S$ lie in distinct components of $G-y$. Then deleting $y$ disconnects $G[Q]$, so $(y,Q)\in W$. Finally, $Q_0\setminus(U\cup\{y\})$ is a $y$-induced path set, whereas $Q\setminus(U\cup\{y\})=S\in \mathcal{E}(G_{y,B},y)$ is not. Thus the two neighbors are distinct. Hence, $d_F(u)\ge 2$. 
\end{proof}
We next show that the added edges preserve the degree bound on the $W$ side.
\begin{lemma}\label{lemWFdeg}
For any vertex $v=(y,Q)\in W$, $d_{F}(v)\le 2$.
\end{lemma}
\begin{proof}
Fix $v=(y,Q)\in W$. If no added edge is incident with $(y,Q)$, apply Lemma \ref{lemWHDegree}. Otherwise, the construction of an added edge shows that $Q\setminus\{y\}$ meets exactly two components $B$ and $D$ of $G-y$. Let $Q_B=Q\cap V(B)$ and $Q_D=Q\cap V(D)$. 

For each neighbor $(z,T)$ of $(y,Q)$, the set $T$ is one of $Q_B$, $Q_D$. Indeed, for an edge of $H$, let $P$ be the corresponding $(z,T)$-path ending at $y$ and satisfying $Q=T\cup V(P)$. The two nonempty sets $T$ and $V(P)\setminus\{y\}$ are connected and together cover $Q\setminus\{y\}$. Each lies in one component of $G-y$, so they must occupy different components. For an added edge, $T$ lies in one component of $G-y$ and the nonempty set assigned to $z$ lies in the other, by construction.

Fix the choice $T=Q_D$. An edge of $H$ with this choice requires $G[Q_B\cup\{y\}]$ to be a path with endpoint $y$. Such a path uniquely determines $z$ as its other endpoint. An added edge with the same choice requires $Q_B=\phi_{y,B}(z)$, which determines at most one $z$ by injectivity. In the latter case, $Q_B\in \mathcal{E}(G_{y,B},y)$. Since $G_{y,B}$ is induced in $G$, this precludes $G[Q_B\cup\{y\}]$ from being a path with endpoint $y$. The two cases are therefore mutually exclusive. Thus at most one neighbor has $T=Q_D$. Interchanging $B$ and $D$ gives the same bound for $T=Q_B$, and hence $d_F(v)\le 2$. 
\end{proof}

Now we are ready to prove Theorem \ref{ThmLowBound}.
\begin{MainThmproof}
Counting the edges of $F$ by their two endpoints gives \[|E(F)|=\sum_{u\in Y}d_F(u)=\sum_{v\in W}d_F(v).\]
Lemmas \ref{lemYFdeg} and \ref{lemWFdeg} yield $2|Y|\le |E(F)|\le 2|W|$. By Lemma \ref{lemMainEqua}, we have $2S(G)-nN(G)\ge n$. For $G=K_n$, every nonempty vertex subset is a connected set and each vertex belongs to $2^{n-1}$ such sets. Thus $N(K_n)=2^n-1$ and $S(K_n)=n2^{n-1}$, giving equality. 
\end{MainThmproof}
The same bound holds for every $2$-connected graph, even when its minimum degree is two. Indeed, the separation argument preceding Lemma \ref{lemYFdeg} uses only connectedness. A vertex $(x,U)\in Y$ of degree one in $H$ would yield a vertex $y$ separating $x$ from $U$, contrary to $2$-connectivity. By Lemmas \ref{lemYHDegree} and \ref{lemWHDegree}, counting the edges of $H$ already gives $|Y|\le |W|$, so Lemma \ref{lemMainEqua} applies.

\section{Proof of Theorem \ref{ThmUpBound}}\label{DGUpBound}
Our first step is to count the vertices that can be deleted from a connected induced subgraph while preserving connectivity. We use the block structure of an arbitrary connected graph for this count. The minimum-degree assumption will enter when we compare the counts for different  induced subgraphs. 

Let $G$ be a connected graph of order at least two. A \emph{block} of $G$ is either a maximal $2$-connected subgraph or a cut-edge of $G$. A block is called a \emph{bridge block} if it is a cut-edge. Choose any vertex $v$ and any block $B$ of the graph $G$. The \emph{expanded block-cut tree} $T_G$ of $G$ has a vertex $v'$ for each vertex $v$ and a vertex $B'$ for each block $B$, with $v'B'$ an edge precisely when $v\in V(B)$. Clearly, $T_G$ is a tree. Note that the leaves of $T_G$ correspond exactly to the non-cut vertices of $G$. For a cut vertex $v$, observe that $d_{T_G}(v')$ is the number of components of $G-v$. 

Partition $V(G)$ into the set $V_1(G)$ of non-cut vertices, the set $V_2(G)$ of cut vertices of degree two, and the set $V_3(G)$ of cut vertices of degree at least three. Define
 \[\mathcal{P}(G)=\{(u,v):uv\in E(G),~u\notin CV(G),~v\in CV(G-u), d_G(v)=3\}\]
and let $p(G)=|\mathcal{P}(G)|$. A path from $u$ to $v$ is called a $u$--$v$ path. 

The next lemma controls the contribution to $p(G)$ of a fixed non-cut vertex in the second position.
\begin{lemma}\label{MostNeighbor}
If $v$ is a non-cut vertex of degree three in $G$, then at most one neighbor $u$ of $v$ satisfies $(u,v)\in \mathcal{P}(G)$. 
\end{lemma}
\begin{proof}
Write $N_G(v)=\{u_1,u_2,u_3\}$ and suppose that $(u_i,v)\in \mathcal{P}(G)$ for every $i\in\{1,2\}$. The graph $G-u_1$ is connected, and $v$ is a cut vertex of degree two in it. Thus $u_2$ and $u_3$ lie in distinct components of $G-\{u_1, v\}$. Since $v\notin CV(G)$, $G-v$ is connected. It follows that every $u_2$--$u_3$ path in $G-v$ passes through $u_1$. Interchanging $u_1$ and $u_2$, we see that every $u_1$--$u_3$ path in $G-v$ passes through $u_2$. Now take a $u_2$--$u_3$ path in $G-v$. Its subpath from $u_1$ to $u_3$ avoids $u_2$, a contradiction. 
\end{proof}

To bound the total charge assigned below, we use a tree identity that relates the degrees of the internal nodes to the number of leaves. 


\begin{lemma}\label{CountDegreeLem}
Let $T$ be a tree of order at least two with $t$ leaves. Then  
\[\sum_{\substack{u\in V(T),\\d_T(u)\ge 2}}(d_T(u)-2)=t-2.\]
\end{lemma}
\begin{proof}
Since $T$ is a tree, we have $|E(T)|=|V(T)|-1$. Then the classical handshaking lemma gives
 \[\sum_{u\in V(T)}(d_T(u)-2)=2|E(T)|-2|V(T)|=-2.\]
The leaves contribute \[\sum_{\substack{u\in V(T),\\d_T(u)=1}}(d_T(u)-2)=-t,\]
which gives the identity. 
\end{proof}
We now use the expanded block-cut tree to bound $|V_3(G)|$ and $p(G)$ together. This joint estimate will account for degree-two cut vertices when we sum over connected sets. 

\begin{lemma}\label{InequaLem}
If $G$ is a connected graph of order at least two, then \[|V_3(G)|+p(G)\le 4|V_1(G)|-8.\]
\end{lemma}
\begin{proof}
Let $T=T_G$. Give one unit of charge to each vertex of $V_3(G)$ and each ordered pair in $\mathcal{P}(G)$. The vertices of $T$ initially have charge zero.  Assign each unit to a vertex of $T$ as follows.

\noindent {\bf (i)} For each $v\in V_3(G)$ with $d_T(v')\ge 3$, assign its unit to $v'$. If $d_T(v')=2$, at least one of the two blocks containing $v$ is a non-bridge block, since $d_G(v)\ge 3$. Choose one such block $B$ and assign the unit to $B'$.

\noindent {\bf (ii)}  For each $(u,v)\in \mathcal{P}(G)$, distinguish two cases. If $v\in CV(G)$, then $v\in V_3(G)$, so assign the unit of $(u,v)$ to the same vertex of $T$ as the unit of $v$.  If $v\notin CV(G)$, assign the unit $(u,v)$ to the vertex of $T$ corresponding to the unique block containing $v$. 

\begin{claim}\label{MainClaim}
Every vertex $x$ of $T$ with $d_T(x)\ge 2$ receives at most $4(d_T(x)-2)$ units. 
\end{claim}
\begin{proof}
Note that $x$ can receive charge from vertices of $V_3(G)$ and members of $\mathcal{P}(G)$. First consider a vertex  $x=v'$. If $d_T(v')=2$, it receives no charge. If $d_T(v')\ge 3$, it receives at most the unit of $v$ unless a pair $(u,v)\in \mathcal{P}(G)$ contributes as well. In the latter case $3\le d_T(v')\le d_G(v)=3$, and at most three neighbors $u$ can contribute. Thus $v'$ receives at most four units, as required.

Consider a vertex $x=B'$ corresponding to the bridge block $B$. Then $B'$ has degree two and receives no charge. Indeed, rule {\bf (i)} assigns charge only to vertices of the form $v'$ and to vertices corresponding to non-bridge blocks. Under rule {\bf (ii)}, a pair with a cut vertex as its second entry follows rule {\bf (i)}, and a non-cut vertex whose unique block is a bridge has degree one, so it cannot be the second entry of a pair in $\mathcal{P}(G)$.

It remains to consider a vertex $x=B'$ corresponding to the non-bridge block $B$. Let $b$ and $c$ denote the numbers of non-cut vertices and cut vertices of $G$ in $B$, respectively. Thus $d_T(B')=b+c\ge 3$. The vertices of $V_3(G)$ contribute at most $c$ units to $B'$. If $(u,v)\in \mathcal{P}(G)$ contributes to $B'$ and $v\notin CV(G)$, then both $u$ and $v$ are non-cut vertices of $G$ in $B$. By Lemma \ref{MostNeighbor}, these pairs contribute at most $b$ units. There are no such pairs if $b\le 1$. There are also none if $(b,c)=(2,1)$, because $B$ is then a triangle and its non-cut vertices have degree two in $G$.

Now consider a pair $(u,v)$ that contributes to $B'$ with $v\in CV(G)$. We have $d_G(v)=3$ and $d_T(v')=2$.  The block $B$ contains at least two neighbors of $v$, and the other block contains at least one. Thus exactly two neighbors lie in $B$. If $u$ were the third neighbor, the two neighbors of $v$ in $G-u$ would be joined in $B-v$. Since $G-u$ is connected, every component of $G-\{u,v\}$ contains a remaining neighbor of $v$. It would follow that $G-\{u,v\}$ is connected, contrary to $v\in CV(G-u)$. Hence $u$ is one of the two neighbors of $v$ in $B$, and it is a non-cut vertex of $G$. Each of the $c$ possible second entries $v$ therefore accounts for at most $\textup{min}\{2,b\}$ such pairs.

Let $y$ denote the charge received by $B'$. The above estimates give
\[
y\le 
\begin{cases}
c+\textup{min}\{2c,bc\}, &\quad \text{if } b\le 1\textup{ or }(b,c)=(2,1);\\
c+b+\textup{min}\{2c,bc\}, &\quad\text{if } b\ge 2\textup{ and }(b,c)\ne (2,1).
\end{cases}
\]
For $b=0$, we have $c\ge 3$ and \[y\le c\le 4(c-2)=4(d_T(B')-2).\]
For $b=1$, we have $c\ge 2$ and  \[y\le 2c\le 4(c-1)=4(d_T(B')-2).\]
For $b\ge 3$, the inequality $3b+c-8\ge 0$ gives \[y\le b+3c\le 4b+4c-8=4(d_T(B')-2).\]
If $b=2$ and $c\ge 2$, then \[y\le 3c+2\le 4c=4(d_T(B')-2).\]
Finally, if $(b,c)=(2,1)$, the first bound gives $y\le 3<4=4(d_T(B')-2)$. This proves Claim \ref{MainClaim}.
\end{proof}

 The leaves of $T$ correspond to the vertices of $V_1(G)$ and receive no charge. Since every unit was assigned exactly once, Claim \ref{MainClaim} and Lemma \ref{CountDegreeLem} give \[|V_3(G)|+p(G)\le 4\sum_{\substack{x\in V(T),\\d_T(x)\ge 2}}(d_T(x)-2)=4|V_1(G)|-8.\qedhere\]
\end{proof}

We now apply Lemma \ref{InequaLem} to the connected induced subgraphs of a connected graph $G$ of order $n$. For every $U\in\mathcal{C}(G)$, let $\alpha (U)$ count the vertices $x\in U$ with $U\setminus\{x\}\in\mathcal{C}(G)$, and let $\beta (U)$ count the vertices $x\notin U$ with $U\cup\{x\}\in\mathcal{C}(G)$. Let
  \[A=\{(x,U):U\in\mathcal{C}(G),~x\in U,\textup{ and }U\setminus\{x\}\in \mathcal{C}(G)\}\] and let $B=\{(x,U):U\in\mathcal{C}(G),~x\in V(G)\setminus U,\textup{ and }U\cup\{x\}\in \mathcal{C}(G)\}$. Then
\begin{equation}\label{ABequ}
|A|=\sum_{U\in\mathcal{C}(G)} \alpha (U)\textup{ and }|B|=\sum_{U\in\mathcal{C}(G)} \beta (U).
\end{equation}
Define $g:A\rightarrow B$ by $g(x,U)=(x,U\setminus\{x\})$. Clearly, $g$ is a bijection. For fixed $U$, an outside vertex fails to extend $U$ precisely when it has no neighbor in $U$. As $U$ varies, these pairs $(x,U)$ form the family $Y$ defined in Section \ref{DGLowBound}. Thus
\begin{equation}\label{alphaequ}
|A|=|B|=\sum_{U\in\mathcal{C}(G)} \beta (U)= \sum_{U\in\mathcal{C}(G)} (n-|U|)-|Y|=nN(G)-S(G)-|Y|.
\end{equation}

For $U\in\mathcal{C}(G)$ with $|U|\ge 2$, let $H=G[U]$. Then $\alpha (U)=|V_1(H)|$. Let $z(U)=|V_2(H)|$, $h(U)=|V_3(H)|$, and $q(U)=p(H)$. Since $|U|=\alpha (U)+z(U)+h(U)$, Lemma \ref{InequaLem} gives 
\begin{equation}\label{Uge2eq}
5\alpha (U)-|U|-2=4|V_1(H)|-|V_3(H)|-|V_2(H)|-2\ge q(U)-z(U)+6.
\end{equation}
For $U\in\mathcal{C}(G)$ with $|U|=1$, deletion leaves the empty set, so $\alpha (U)=0$ and 
\begin{equation}\label{Uge1eq}
5\alpha (U)-|U|-2=-3.
\end{equation}

To sum (\ref{Uge2eq}), we compare the total contributions of $z(U)$ and $q(U)$. Let $L=\{(v,U): U\in\mathcal{C}(G), v\in CV(G[U]),\textup{ and }d_{G[U]}(v)=2\}$ and let \[I=\{(u,v,S):S\in \mathcal{C}(G), (u,v)\in \mathcal{P}(G[S])\}.\] 
Note that if $|U|=2$, then $z(U)=0$. Note that if $2\le|U|\le 3$, then $q(U)=p(G[U])=0$. So we have 
\begin{equation}\label{LIeq}
|L|=\sum_{\substack{U\in \mathcal{C}(G),\\|U|\ge 2}}z(U)\quad \textup{and}\quad |I|=\sum_{\substack{U\in \mathcal{C}(G),\\|U|\ge 2}}q(U)=\sum_{\substack{U\in \mathcal{C}(G),\\|U|\ge 2}}p(G[U]).
\end{equation}
The minimum-degree assumption lets us add a neighbor of each marked cut vertex. This gives the required injection from $L$ to $I$.
\begin{lemma}\label{ILinequality}
If $\delta(G)\ge 3$, then $|L|\le |I|$.
\end{lemma}
\begin{proof}
Suppose that $|V(G)|=n$ and $V(G)=\{v_1,v_2,\ldots,v_n\}$. For each $i\in\{1,2,\ldots,n\}$, let $\sigma (v_i)=i$. Let $(v,U)\in L$. Then $d_{G[U]}(v)=2$. Since $d_G(v)\ge \delta(G)\ge 3$, we have $N_G(v)\setminus U\ne\emptyset$. Let $u$  be the vertex of $N_G(v)\setminus U$ with the smallest value of $\sigma$, and set $S=U\cup\{u\}$. 

We claim that $(u,v,S)\in I$. In fact, since $U\in \mathcal{C}(G)$ and $u\in N_G(v)\setminus U$, we have $S\in\mathcal{C}(G)$. Since $G[S]-u=G[U]$ is connected, $u\notin CV(G[S])$. By the definition of $L$, we have $v\in CV(G[U])$ and $d_{G[S]}(v)=d_{G[U]}(v)+1=3$. So $(u,v)\in \mathcal{P}(G[S])$. Hence, $(u,v,S)\in I$.

Define $\eta:L\rightarrow I$ by $\eta(v,U)=(u,v,S)$. Clearly, the map $\eta$ is an injection. Therefore, $|L|\le |I|$. 
\end{proof}
Now we are ready to prove Theorem \ref{ThmUpBound}.
\begin{MainThmproofSec}
Let $t$ be the number of triangles in $G$. If $G[U]$ is a triangle, then $\alpha(U)=3$ and $q(U)=z(U)=0$. Thus the two sides of (\ref{Uge2eq}) are $10$ and $6$, respectively. Summing  (\ref{Uge2eq}) over the $N(G)-n$ sets of order at least two gives an extra four units for each triangle. Combining this with the $n$ singleton contributions in (\ref{Uge1eq}), and using (\ref{ABequ}), (\ref{alphaequ}), (\ref{LIeq}) and Lemma \ref{ILinequality}, we obtain
\begin{align*}
5nN(G)-6S(G)-2N(G)-5|Y|&=5|A|-S(G)-2N(G)\\
&\ge |I|-|L|+6N(G)-9n+4t\\
&\ge 6N(G)-9n+4t.
\end{align*}
Rearranging gives  
\begin{equation}\label{DGUp}
D(G)=\frac{S(G)}{nN(G)}\le \frac{5}{6}-\frac{4}{3n}+\frac{9n-5|Y|-4t}{6nN(G)}.
\end{equation}

Let $r=|E(\overline G)|$, where $\overline G$ is the complement of $G$. Each missing edge $uv$ gives two distinct pairs in $Y$, namely $(u,\{v\})$ and $(v,\{u\})$, so $5|Y|\ge 10r$. Since $\delta(G)\ge 3$, we have $n\ge 4$. 

Suppose first that $n\ge 7$. Every triple that does not span a triangle contains a missing edge, and each missing edge belongs to $n-2$ triples. Thus $\binom{n}{3}\le t+(n-2)r$. Since $4\ge 10/(n-2)$, we obtain
\[10r+4t\ge 10r+\frac{10t}{n-2}\ge \frac{10}{n-2}\binom{n}{3}=\frac{5n(n-1)}{3}>9n.\]
Since $n-1\ge 6$, the last inequality is strict. The final term in (\ref{DGUp}) is therefore negative. As $4/3>6/5$, we obtain $D(G)<\frac{5}{6}-\frac{6}{5n}$. 

If $n=6$, then $\delta(G)\ge 3$ gives $|E(G)|\ge 9$. Each connected set $U$ contributes $19-5|U|$ to $19N(G)-5S(G)$. In particular, the six singleton sets contribute $14$ each, and at least nine two-element connected sets contribute $9$ each. The contributions from three-element connected sets are positive. For sets of sizes four, five, and six, we obtain a lower bound by counting every vertex subset of those sizes, since their contributions are negative. Thus
\[19N(G)-5S(G)\ge 14\cdot 6+9\cdot 9-\binom{6}{4}-6\binom{6}{5}-11=103>0.\]
Hence $D(G)=S(G)/(6N(G))<19/30=\frac{5}{6}-\frac{6}{5n}$. 

If $n=5$, each connected set $U$ contributes $89-30|U|$ to $89N(G)-30S(G)$. All five singletons are connected, and two-element connected sets contribute positively. Counting every subset of size at least three in the negative terms gives 
\[89N(G)-30S(G)\ge 5\cdot 59-\binom{5}{3}-31\binom{5}{4}-61=69>0.\]
Hence $D(G)<89/150=\frac{5}{6}-\frac{6}{5n}$. 

Finally, if $n=4$, then $G\cong K_4$. Corollary \ref{CorMain} gives $D(G)=\frac{8}{15}=\frac{5}{6}-\frac{6}{5n}$. Thus equality holds if and only if $G\cong K_4$.
\end{MainThmproofSec}

\section*{Declarations}
The authors declare that they have no known competing financial interests or personal relationships that could have appeared to influence the work reported in this paper.
\section*{\bf\Large Availability of Data and Materials}  
Not applicable.
\section*{Acknowledgments}
This research is supported by National Key R\&D Program of China under grant number 2024YFA1013900, NSFC under grant number 12471327, Natural Science Foundation of Fujian Province under grant number 2024J01875, Science-Technology Foundation of Putian University under grant number 2023059.


\begin{thebibliography}{10}
\small \setlength{\itemsep}{-.10mm}


\bibitem{Chen2026Ma}
J. Chen and H. Ma,
A proof of Vince's conjecture on the average order of connected induced subgraphs,
arXiv: 2610.27553 (2026).



\bibitem{Hasle2014JCTB}
J. Haslegrave,
Extremal results on average subtree density of series-reduced trees,
J. Combin. Theory Ser. B 107 (2014) 26--41.


\bibitem{Hasle2022DM}
J. Haslegrave,
The path minimises the average size of a connected induced subgraph,
Discrete Math. 345 (2022)  Article 112799.


\bibitem{Jamison1983JCTB}
R. Jamison,
On the average number of nodes in a subtree of a tree,
J. Combin. Theory Ser. B 35 (1983) 207--223.


\bibitem{Jamison1984JCTB}
R. Jamison,
Monotonicity of the mean order of subtrees,
J. Combin. Theory Ser. B 37 (1984) 70--78.


\bibitem{Kroeker2018JCMol}
M. E. Kroeker, L. Mol, and O. Oellermann,
On the mean connected induced subgraph order of cographs,
Australas. J. Combin. 71 (2018) 161--183.


\bibitem{Meir1983Moon}
A. Meir and J. W. Moon,
On subtrees of certain families of rooted trees,
Ars Combin. 16 (1983) 305--318.


\bibitem{Mol2019Oellermann}
L. Mol and O. Oellermann,
Maximizing the mean subtree order,
J. Graph Theory 91 (2019) 326--352.


\bibitem{Stephens2018Oellermann}
A. M. Stephens and O. Oellermann,
The mean order of sub-$k$-trees of $k$-trees,
J. Graph Theory 88 (2018) 61--79.

\bibitem{Vince2010JCTBWang}
A. Vince and H. Wang,
The average order of a subtree of a tree,
J. Combin. Theory Ser. B 100 (2010) 161--170.


\bibitem{Vince2022JCTB}
A. Vince,
A lower bound on the average size of a connected vertex set of a graph,
J. Combin. Theory Ser. B 152 (2022) 153--170.

\bibitem{Vince2020JGT}
A. Vince,
The average size of a connected vertex set of a graph--Explicit formulas and open problems,
J. Graph Theory 97 (2020) 82--103.


\bibitem{Vince2021DM}
A. Vince,
The average size of a connected vertex set of a $k$-connected graph,
Discrete Math.  344 (2021) Article 112523.

\bibitem{Wagner2016JGTWang}
S. Wagner and H. Wang,
On the local and global means of subtree orders,
J. Graph Theory 81 (2016) 154--166.

\bibitem{Yan2006Yeh}
W. Yan and Y. Yeh,
Enumeration of subtrees of trees,
Theoret. Comput. Sci. 369 (2006) 256--268.

\bibitem{Hasle2022JGT}
J. Haslegrave,
The number and average size of connected sets in graphs with degree constraints,
J. Graph Theory 100 (2022) 530--542.



\end{thebibliography}
\end{document}